\documentclass[11pt]{article}
\usepackage[T1]{fontenc}
\usepackage{lmodern,amsmath,amssymb,amsthm,microtype}
\usepackage[a4paper,hmargin=1.02in,vmargin=1.00in]{geometry}

\numberwithin{equation}{section}
\newtheorem{theorem}{Theorem}[section]

\newcommand{\R}{\mathbb R}

\title{Global existence of solutions to the two dimensional Keller-Segel system with Neumann boundary condition}

\author{%
Li Ma\thanks{
School of Mathematics and Physics,
University of Science and Technology Beijing,
Beijing 100083, China.
Email: \texttt{nuslma@126.com}.}
}
\date{July 2026}
\vspace{-2em}
\begin{document}
\maketitle
\vspace{-2em}
\begin{abstract}
In this paper, we consider the global solution existence of the two dimensional Keller-Segel system with Neumann boundary condition on a bounded regular domain in the plane. The key steps are to use the heat kernel estimate and the Moser-Trudinger inequality to obtain the uniform $L^\infty$ estimate.

\smallskip
\noindent\textbf{2020 Mathematics Subject Classification.} 35K59, 35Q92, 92C17, 35K57

\noindent\textbf{Keywords.} Global existence, Keller-Segel system, Moser-Trudinger inequality.
\end{abstract}


\tableofcontents{}

\section{Introduction}
In this paper, we consider the global existence of the two dimensional Keller-Segel system on bounded regular domain in the plane.
The most used form of  Keller-Segel system is the coupling two parabolic equations
\begin{align*}
\left\{ \begin{array}{l l} U_t&=div \left (\nabla U-\phi(U)\nabla \psi(V) \right), \ \ \text{in} \ \Omega\times (0,T)\\
V_t&=\Delta V-\beta V+\lambda U +b,\ \ \ \text{in} \ \Omega\times (0,T)\end{array} \right.
\end{align*}
with the Neumann boundary condition that $\nabla_\nu U=0, \nabla_\nu V=0$ on the boundary $\partial \Omega$ and the regular initial data $(U_0,V_0)$. Here,  $\Omega\subset \R^n$ is a regular bounded domain, $\lambda,\beta, b$ are constants,  and $\phi, \psi$ are regular functions on $\R$. The local existence of the UV-system above can be obtained by standard parabolic theory \cite{QS19}.

Typical example is $\phi(U)=\lambda U, \psi(V)=V$ and one consider the the special solution with  $\nabla U=\lambda U \nabla V$. In this case,
$\nabla(\log U-\lambda V)=0$ and $U=C\exp (\lambda V)$. Since $U$ is the density with $\int_{\Omega} U=1$, we know that $C=\frac{1}{\int_{\Omega} \exp (\lambda V)}$ and $U=\frac{\exp (\lambda V)}{\int_{\Omega} \exp (\lambda V)}$. The requirement about $V$ is that $ \int_{\Omega} V=0$. Using this in the second equation, we know that $b=-\lambda \frac{1}{|\Omega|}$. So we consider in this paper the Keller-Segel equation
\begin{align}\label{eq:KS}
\left\{ \begin{array}{l l} u_{t} = \Delta u - \beta u + \lambda \left(\frac {e^{u}}{\int_{\Omega} e^{u} d x} - 1\right),\ \  & x  \in \Omega , \ t > 0, \\ \partial_{\nu} u = 0,\  \ x \in \partial \Omega ,\  t > 0,\ \ \ \  u (x, 0)& = u_{0} (x) \end{array} \right.
\end{align}

Our main result is below.
\begin{theorem}\label{thm:main} Suppose $ \Omega \subset \mathbb{R}^{2} $ is  a bounded connected $ C^{2} $ domain and
$$
0 < \lambda < 4 \pi , \quad \beta \geq 0.
$$
Assume that the initial data
$$
u_{0} \in C^{2 + \alpha} (\overline {{\Omega}}), \quad \partial_ {\nu} u_{0} = 0 \quad \text {on}\ \partial \Omega .
$$
 Let $u$ be the maximal classical solution to  the equation \eqref{eq:KS}.
We further assume that either of the following
$$
\beta > 0,
$$
or
$$
\beta = 0, \quad | \Omega | = 1,
$$
holds true. Then the solution is a global one and there is a constant
$$
C = C \left(\Omega , \lambda , \beta , u_{0}\right) > 0
$$
such that
$$
\sup_{t \geq 0} \| u (t) \|_{L^{\infty} (\Omega)} \leq C.
$$
Furthermore, the global solution $u(t)$ sub-converges to a stationary solution $u_\infty$.
\end{theorem}

We use Moser-Trudinger inequality \cite{T67} \cite{Moser} to prove the result above. As for the asymptotic behavior of the global solution, we can expect that the limit $u_\infty$ is unique and satisfies the equation
 $$
 \Delta u - \beta u + \lambda \left(\frac {e^{u}}{\int_{\Omega} e^{u} d x} - 1\right)=0, \ \ \text{in}\ \Omega.
 $$ In the interesting work \cite{W22}, two dimensional Moser-Trudinger inequality has been used to study some degenerate equations. In the work \cite{HW01}, the finite time blow-up result has been established. In the work \cite{WW02}, the stationary solution sequence to \eqref{eq:KS} has been studied as $\lambda\to 4\pi m$, $m\in \mathbb Z$.

When $\Omega=\R^2$, the elliptic equation \eqref{eq:KS} should be replaced by
\begin{equation}\label{eq:KS1}
u_{t} = \Delta u - \beta u + \lambda (\frac{e^{u}}{\int _{\R^n} e^{u}}- f(x))
\end{equation}
with the regular initial data $u_0$ with  $\int_{\R^2} \exp u_0 \ dx<\infty$, where $f(x)$ is a given regular function in $\R^n$ with $\int_{\R^n} f(x)dx=1$.
It is still interesting to find a global solution for this problem with $\int_{\R^2} \exp u \ dx<\infty$.

In the $UV$-system above, we may put $\phi(U)=U$ and let
$\nabla U=U\nabla \psi(V)$.
Then
$\nabla (\log U-\psi(V))=0$ and then $ U = C \exp \psi(V)$. Assume that $\psi(V)=\log (\Gamma +|V|^p)$ for some non-negative constant $\Gamma>0$. Then $U=C(\Gamma +|V|^p)$ and by $\int_\Omega U=1$, we know that $C=\frac{1}{\Gamma |\Omega| +\int_\Omega|V|^p}$. Then we are led to study the equation
\begin{equation}\label{eq:KS2}
V_t=\Delta V-\beta V+\lambda \frac{\Gamma +|V|^p}{\Gamma |\Omega| +\int_\Omega|V|^p}  +b,\ \ \ \text{in} \ \Omega\times (0,T)
\end{equation}
with Neumann boundary condition. The assumption $\int_\Omega V=0$ implies that $b=-\frac{\lambda}{|\Omega|}$.
For this case, one may use the non-local parabolic theory \cite{QS19} to obtain a similar result as  Theorem \ref{thm:main} for any $\lambda>0$ with dimension $n=2$ or $n=3$.
For example, we may let $p=2$ and $\Gamma=0$. Then the equation is
\begin{equation}\label{eq:KS3}
V_t=\Delta V-\beta V+\lambda (\frac{V^2}{\int_\Omega V^2}  - \frac{1}{|\Omega|}),\ \ \ \text{in} \ \Omega\times (0,T).
\end{equation}

 When $\Omega=\R^n$, the equation can be replaced by the non-local parabolic equation
 \begin{equation}\label{eq:KS4}
 V_t=\Delta V-\beta V+\lambda (\frac{V^2}{\int_{\R^2} V^2} -f(x))
 \end{equation}
where $f(x)$ is a given regular function with $\int_{\R^2} f(x)\ dx=1$.
 For $\psi(V)=\mu V^2$ and $U=C \exp (\mu V^2)$, it seems to be a difficult equation for $\mu>0$ and we leave it open to study.

The proof of Theorem \ref{thm:main} is in the next section.

\section{ Uniform estimate for two dimensional subcritical case }
In this section we prove Theorem \ref{thm:main}.
We prove this result in steps below.

\subsection{ Step one: local solution and extension criterion}

Define the nonlinear operator
$$
\mathcal {N} (u) = - \beta u + \lambda \left(\frac {e^{u}}{\int_{\Omega} e^{u}} - 1\right),
$$
on the bounded subsets of the space $C(\overline{\Omega})$. Then the mapping  $u \mapsto \mathcal{N}(u)$  is locally bounded and locally Lipschitz.

In fact, if
$$
\| u \|_{\infty}, \| w \|_{\infty} \leq R,
$$
then
$$
| \Omega | e^{- R} \leq \int_{\Omega} e^{u}, \int_{\Omega} e^{w} \leq | \Omega | e^{R}.
$$
 From this and the locally Lipschtiz property of the exponential function, we know that
$$
\left\|\frac{e^{u}}{\int_{\Omega} e^{u}} -\frac{e^{w}}{\int_{\Omega} e^{w}} \right\|_{\infty} \leq C_{R} \| u - w \|_{\infty}.
$$

By standard semi-linear parabolic equation theory  we know that the maximal existing time
$$
T_{\max } \in (0, \infty ]
$$
and there is a unique classical solution
$$
u \in C^{2 + \alpha , 1 + \alpha / 2} \left(\bar {\Omega} \times [ 0, T ]\right)
$$
for any $ T< T_{\mathrm{max}} $. Furthermore, it satisfies the extending criterion that
$$
T_{\max } < \infty \Rightarrow \lim_{t \uparrow T_{\max }} \sup_{u (t)} \| u (t) \|_{L^{\infty} (\Omega)} = \infty .
$$

Hence, we only need to establish a uniform estimate which is independent of time intervals.

\subsection{ Step two: space average separation}

Define
$$
m(t) =\frac{1}{| \Omega |} \int_{\Omega} u(x, t) dx
$$
and
$$
v(x, t) = u(x, t) - m(t).
$$

Note that
$$
\int_{\Omega} v(x, t) d x = 0
$$
holds true for any $ t < T_{\mathrm{max}} $.

We integrate about the equation over the domain  $ \Omega $.  By using the Neumann condition, we obtain
$$
\int_{\Omega} \Delta u dx = \int_ {\partial \Omega} \partial_ {v} u dS = 0.
$$

We also have $$
\int_{\Omega}\frac{e^{u}}{\int_{\Omega} e^{u}} d x = 1.
$$
Then
$$
\frac {d}{d t} \int_{\Omega} u d x = - \beta \int_{\Omega} u d x + \lambda (1 - | \Omega |).
$$
Dividing $ |\Omega| $ we obtain
$$
m^{\prime}(t) = - \beta m(t) + \lambda \left(\frac {1}{| \Omega |} - 1\right).
$$
If $ \beta >0 $, then
$$
m(t) = e^{- \beta t} m(0) +\frac{\lambda}{\beta} \left(\frac {1}{| \Omega |} - 1\right) \left(1 - e^{- \beta t}\right).
$$
By this, we have
$$
\sup_{t < T_{\max }} | m(t) | \leq | m(0) | +\frac{\lambda}{\beta} \left|\frac{1}{| \Omega |} - 1 \right|.
$$

If $ \beta=0 $ and $ |\Omega|=1 $, then
$$
m^{\prime}(t) = 0,
$$
and
$$
m(t) = m(0).
$$
Hence, under the assumptions of our conclusion, we always have
$$
\sup_{t < T_{\max }} | m(t) | \leq C.
$$

Note that if
$$
\beta = 0\quad \text{and} \quad | \Omega | \not= 1,
$$
then
$$
\boxed {m(t) = m(0) + \lambda \left(\frac {1}{| \Omega |} - 1\right) t,}
$$
which means that the average value grows linearly, and there is no uniform estimate. Hence the assumption about the average value is necessary.

\subsection{ Step three: the equation for zero average }

Since
$$
u = v + m(t),
$$
we have
$$
e^{u} = e^{m(t)} e^{v}
$$
and
$$
\int_{\Omega} e^{u} = e^{m(t)} \int_{\Omega} e^{v}.
$$
Hence, the normalized exponential term satisfies
$$
\frac {e^{u}}{\int_{\Omega} e^{u}} =\frac{e^{v}}{\int_{\Omega} e^{v}}.
$$

Denote
$$
\rho (x, t) =\frac{e^{v (x , t)}}{\int_{\Omega} e^{v (y , t)} d y}.
$$
Then
$$
\rho \geq 0, \quad \int_{\Omega} \rho (x, t) d x = 1.
$$
By $v_{t} = u_{t} - m^{\prime}(t)$, and inserting it to $m^{\prime}$'s equation we obtain
$$
 v_{t} = \Delta v - \beta v + \lambda \left(\rho -\frac{1}{| \Omega |}\right) .
$$
That is,
$$
\left\{ \begin{array}{l l} v_{t} = \Delta v - \beta v + \lambda \left(\frac {e^{v}}{\int_{\Omega} e^{v}} -\frac{1}{| \Omega |}\right), & x \in \Omega , \\ \partial_ {\nu} v = 0, & x \in \partial \Omega , \\ \int_{\Omega} v = 0. \end{array} \right.
$$
The average of the inhomogeneous term is zero since
$$
\int_{\Omega} \left(\rho -\frac{1}{| \Omega |}\right) d x = 1 - 1 = 0.
$$

\subsection{ Step four: the construction of Lyapunov functional }\label{lyap}

Define on the space of zero average functions
$$
\mathcal {E} (v) =\frac{1}{2} \int_{\Omega} | \nabla v |^{2} d x +\frac{\beta}{2} \int_{\Omega} v^{2} d x - \lambda \log \left(\frac {1}{| \Omega |} \int_{\Omega} e^{v} d x\right).
$$
First, take the time-derivative,
$$
\frac {d}{d t}\frac{1}{2} \int_{\Omega} | \nabla v |^{2} = \int_{\Omega} \nabla v \cdot \nabla v_{t} = - \int_{\Omega} (\Delta v) v_ {t},
$$
where we have used
$$
\partial_ {\nu} v = 0.
$$

Second,
$$
\frac {d}{d t}\frac{\beta}{2} \int_{\Omega} v^{2} = \beta \int_{\Omega} v v_{t}.
$$

Finally,
$$
\frac {d}{d t} \log \left(\frac {1}{| \Omega |} \int_{\Omega} e^{v}\right) =\frac{\int_{\Omega} e^{v} v_{t}}{\int_{\Omega} e^{v}} = \int_{\Omega} \rho v_{t}.
$$
Then
$$
\frac {d}{d t} \mathcal {E} (v (t)) = \int_{\Omega} \left(- \Delta v + \beta v - \lambda \rho\right) v_{t} d x.
$$

Note the v-equation is equivalent to
$$
- \Delta v + \beta v - \lambda \rho = - v_{t} -\frac{\lambda}{| \Omega |}.
$$
Hence,
$$
\frac {d}{d t} \mathcal {E} (v (t)) = - \int_{\Omega} | v_{t} |^{2} d x -\frac{\lambda}{| \Omega |} \int_{\Omega} v_{t} d x.
$$
Since
$$
\int_{\Omega} v (x, t) d x = 0,
$$
we have
$$
\int_{\Omega} v_{t} (x, t) d x = 0.
$$
By this we get the  energy identity
$$
\frac{d}{d t} \mathcal {E} (v (t)) = - \int_{\Omega} | v_{t} |^{2} d x.
$$
Integrating on time,
$$
 \mathcal {E} (v (t)) + \int_ {0}^{t} \int_{\Omega} \left| v_{s} \right|^{2} dx ds = \mathcal {E} \left(v_{0}\right).
$$

In particular,
$$
\mathcal {E} (v (t)) \leq \mathcal {E} \left(v_{0}\right)
$$
holds true for any $t < T_{\max}$. Note that for $T_{\max}=\infty$, if the solution is uniformly bounded, then we can find  a convergence subsequence with the limit, which satisfies the stationary equation (i.e., $u_t=0$ in \eqref{eq:KS}).

\subsection{ Step five: two dimensional Neumann type  Moser-Trudinger inequality }

Two dimensional Neumann type  Moser-Trudinger inequality \cite{Moser} says that for any function with
$$
w \in H^{1} (\Omega), \quad \int_{\Omega} w d x = 0
$$
there exists a constant $C_{\Omega}$ depending only on  $\Omega$ such that
$$
\left| \log \left(\frac {1}{| \Omega |} \int_{\Omega} e^{w} d x\right) \leq\frac{1}{8 \pi} \int_{\Omega} | \nabla w |^{2} d x + C_{\Omega}. \right|
$$
Here the constant $1/(8\pi)$ is for any domain and for any zero average Neumann case.

Put $w = v(t) $ into this to obtain
$$
\log \left(\frac {1}{| \Omega |} \int_{\Omega} e^{v}\right) \leq\frac{1}{8 \pi} \int_{\Omega} | \nabla v |^{2} + C_{\Omega}.
$$
Then
$$
\mathcal{E} (v) =\frac{1}{2} \int_{\Omega} | \nabla v |^{2} +\frac{\beta}{2} \int_{\Omega} v^{2} - \lambda \log \left(\frac {1}{| \Omega |} \int_{\Omega} e^{v}\right) \geq \left(\frac {1}{2} -\frac{\lambda}{8 \pi}\right) \int_{\Omega} | \nabla v |^{2} +\frac{\beta}{2} \int_{\Omega} v^{2} - \lambda C_{\Omega}.
$$
Since
$~~
\lambda < 4 \pi ,
$
we have
$$
\delta :=\frac{1}{2} -\frac{\lambda}{8 \pi} =\frac{4 \pi - \lambda}{8 \pi} > 0.
$$
Then
$$
 \mathcal {E} (v) \geq \delta \int_{\Omega} | \nabla v |^{2} +\frac{\beta}{2} \int_{\Omega} v^{2} - C. 
$$

On the other hand,
$$
\mathcal {E} (v (t)) \leq \mathcal {E} \left(v_{0}\right).
$$
Then
$$
\delta \int_{\Omega} | \nabla v (t) |^{2} +\frac{\beta}{2} \int_{\Omega} v (t)^{2} \leq \mathcal {E} \left(v_{0}\right) + C.
$$
In particular,
$$
\sup_{t < T_{\max }} \| \nabla v (t) \|_{L^{2} (\Omega)} \leq C.
$$
Since the average value of  $v$ is zero, the Poincare inequality gives
$$
\| v (t) \|_{2} \leq C_{P} \| \nabla v (t) \|_{2}.
$$
Then even for $ \beta=0 $ it still holds
$$
\sup_{t < T_{\max }} \| v (t) \|_{H^{1} (\Omega)} \leq C.
$$
This is the exact place we use the sub-critical condition that
$~~
\lambda < 4 \pi.
$

\subsection{ Step six: uniform $L^2$ estimate for exponential term}

 To use the smoothing property of two-dimensional heat semi-group on $L^{2}\rightarrow L^{\infty}$ we need to show
$$
\rho (t) =\frac{e^{v (t)}}{\int_{\Omega} e^{v (t)}}
$$
is $ L^{2} $ uniform bounded.

First we estimate numerator. We applying Neumann Moser-Trudinger inequality to the function
$$
w = 2 v.
$$

Since
$$
\int_{\Omega} 2 v = 0,
$$
we have
$$
\log \left(\frac {1}{| \Omega |} \int_{\Omega} e^{2 v} d x\right) \leq\frac{1}{8 \pi} \int_{\Omega} | \nabla (2 v) |^{2} d x + C_{\Omega},
$$
i.e.,
$$
\log \left(\frac {1}{| \Omega |} \int_{\Omega} e^{2 v} d x\right) \leq\frac{1}{2 \pi} \int_{\Omega} | \nabla v |^{2} d x + C_{\Omega}.
$$

Since
$$
\sup_{t < T_{\max }} \int_{\Omega} | \nabla v (t) |^{2} d x \leq C,
$$
we have
$$
\sup_{t < T_{\max }} \int_{\Omega} e^{2 v (x, t)} d x \leq C.
$$

We now estimate the denominator. By Jensen inequality, we have 
$$
\frac {1}{| \Omega |} \int_{\Omega} e^{v} d x \geq \exp \left(\frac {1}{| \Omega |} \int_{\Omega} v d x\right).
$$

Since $\int_{\Omega} v = 0$, we have
$$
\frac {1}{| \Omega |} \int_{\Omega} e^{v} d x \geq 1,
$$
i.e.,
$$
\int_{\Omega} e^{v} d x \geq | \Omega |.
$$
Then
$$
\left\| \rho (t) \right\|_{2}^{2} = \int_{\Omega} \left(\frac {e^{v}}{\int_{\Omega} e^{v}}\right)^{2} d x =\frac{\int_{\Omega} e^{2 v} d x}{\left(\int_{\Omega} e^{v} d x\right)^{2}} \leq\frac{1}{| \Omega |^{2}} \int_{\Omega} e^{2 v} d x \leq C.
$$
Hence,
$$
\sup_{t < T_{\max }} \| \rho (t) \|_{L^{2} (\Omega)} \leq C.
$$

By
$$
F (x, t) = \lambda \left(\rho (x, t) -\frac{1}{| \Omega |}\right),
$$
then
$$
\int_{\Omega} F (x, t) dx = 0
$$
and
$$
\left\| F (t) \right\|_{2} \leq \lambda \| \rho (t) \|_{2} + \lambda \left\|\frac{1}{| \Omega |} \right\|_{2} = \lambda \| \rho (t) \|_{2} + \lambda | \Omega |^{-1/2}.
$$
Hence,
$$
\sup_{t < T_{\max }} \| F (t) \|_{2} \leq C.
$$

\subsection{  Step seven: estimate of zero average value heat semi-group }

Denote
$$
A = \Delta_ {N} - \beta ,
$$
where $ \Delta_{N} $ is the Neumann-Laplace operator \cite{QS19}.

Assume that $\mu_{1} > 0$ is the first nontrivial eigenvalue of  $-\Delta_{N}$.
 Suppose $$
\int_{\Omega} f dx = 0.
$$
Then there exists constants$ C, \ \omega > 0 $ such that
$$
 \| e^{t A} f \|_{L^{\infty}} \leq C \left(1 + t^{-1/2}\right) e^{- \omega t} \| f \|_{L^{2}}, \quad t > 0, 
$$
where
$$
0 < \omega < \beta + \mu_{1}.
$$
We now explain this estimate.

\textbf{ A: small time estimate :}

Two dimensional Neumann heat kernel $K_{N}(t,x,y)$ satisfies the upper  Gaussian type bound
$$
\left| K_{N} (t, x, y) \right| \leq C t^{-1} \exp \left(-\frac{\left| x - y \right|^{2}}{C t}\right), \quad 0 < t \leq 1,
$$
then
$$
e^{t \Delta_ {N}} f (x) = \int_{\Omega} K_{N} (t, x, y) f (y) d y.
$$
By Holder inequality we have
$$
\left| e^{t \Delta_ {N}} f (x) \right| \leq \left\| K_{N} (t, x, \cdot) \right\|_{2} \| f \|_{2}.
$$
By
$$
\left\| K_{N} (t, x, \cdot) \right\|_{2} \leq C t^{-1/2},
$$
we have
$$
\| e^{t \Delta_ {N}} f \|_{\infty} \leq C t^{-1/2} \| f \|_{2}, \quad 0 < t \leq 1,
$$
after adding $ -\beta $,
$$
e^{t A} = e^{- \beta t} e^{t \Delta_ {N}},
$$
then
$$
\| e^{t A} f \|_{\infty} \leq C t^{-1/2} e^{- \beta t} \| f \|_{2}.
$$

\textbf{ B: large time estimate:}

If the average value of $f$ is zero, the spectrum gap gives
$$
\| e^{t \Delta_ {N}} f \|_{2} \leq e^{- \mu_{1} t} \| f \|_{2}.
$$

For  $ t\geq 1 $ we use the semi-group property
$$
e^{t A} f = e^{\frac {1}{2} A} e^{(t -\frac{1}{2}) A} f.
$$
The fixing time operator
$$
e^{\frac{1}{2} A}: L^{2} (\Omega) \rightarrow L^{\infty} (\Omega)
$$
is bounded. Then
$$
\| e^{t A} f \|_{\infty} \leq C \| e^{(t -\frac{1}{2}) A} f \|_{2} \leq C e^{- (\beta + \mu) \left(t -\frac{1}{2}\right)} \| f \|_{2} \leq C e^{- \omega t} \| f \|_{2}.
$$

Combining small time and large estimates, we obtain
$$
\left\| e^{t A} f \right\|_{\infty} \leq C \left(1 + t^{-1/2}\right) e^{- \omega t} \| f \|_{2}.
$$

\subsection{ Step eight : using Duhamel's formula to promote to $ L^{\infty} $}

The equation can be written as
$$
v_{t} = A v + F (t),
$$
where
$$
A = \Delta_ {N} - \beta .
$$

Recall the Duhamel formula that
$$
v (t) = e^{t A} v_{0} + \int_ {0}^{t} e^{(t - s) A} F(s) ds.
$$
First, by the contraction property on  $ L^{\infty} $,
$$
\| e^{t A} v_{0} \|_{\infty} \leq e^{- \beta t} \| v_{0} \|_{\infty} \leq \| v_{0} \|_{\infty}.
$$

Second, $ F(s) $ has average value zero. Then we can invoke the semi-group estimate above to get
$$
\left\| \int_ {0}^{t} e^{(t - s) A} F(s) ds \right\|_{\infty} \leq \int_ {0}^{t} \| e^{(t - s) A} F(s) \|_{\infty} ds \leq C \int_ {0}^{t} \left(1 + (t - s)^{-1/2}\right) e^{- \omega (t - s)} \| F(s) \|_{2} ds.
$$
Note
$$
\sup_{s < T_{\max }} \| F (s) \|_{2} \leq C.
$$

Set $ r = t - s $. Then
$$
\left\| \int_ {0}^{t} e^{(t - s) A} F (s) d s \right\|_{\infty} \leq C \int_ {0}^{t} \left(1 + r^{-1/2}\right) e^{- \omega r} d r \leq C \int_ {0}^{\infty} \left(1 + r^{-1/2}\right) e^{- \omega r} d r.
$$
The last integral is finite. In fact,
$$
\int_ {0}^{\infty} e^{- \omega r} d r =\frac{1}{\omega}
$$
and
$$
\int_ {0}^{\infty} r^{-1/2} e^{- \omega r} d r = \sqrt {\frac {\pi}{\omega}}.
$$
Then
$$
\sup_{t < T_{\max }} \left\| \int_ {0}^{t} e^{(t - s) A} F (s) d s \right\|_{\infty} \leq C.
$$

Hence,
$$
\sup_{t < T_{\max }} \| v (t) \|_{L^{\infty} (\Omega)} \leq C.
$$

\subsection{ Step nine: global existence of the solution $u$ }

Since
$$
u(x, t) = v(x, t) + m(t),
$$
we have
$$
\| u (t) \|_{\infty} \leq \| v (t) \|_{\infty} + | m(t) |.
$$
By the argument above we know
$$
\sup_{t < T_{\max }} \| v (t) \|_{\infty} \leq C
$$
and
$$
\sup_{t < T_{\max }} | m(t) | \leq C.
$$
Then
$$
\sup_{t < T_{\max }} \| u (t) \|_{L^{\infty} (\Omega)} \leq C.
$$

By the local solution extension criterion we know that the blow up only occurs when
$$
\| u (t) \|_{\infty} \rightarrow \infty,
$$
which can not occur in our case.
Hence,
$$
T_{\max } = \infty .
$$
We then have
$$
\sup_{t \geq 0} \| u (t) \|_{L^{\infty} (\Omega)} \leq C.
$$

\subsection{ Convergent part for the global flow}

We now summarize what has been done. The assumption that
$$
\lambda < 4 \pi
$$
plays the key role through the use of
 Neumann Moser-Trudinger inequality, which provides the coercivity of the energy functional
$$
\mathcal {E} (v) \geq c \| \nabla v \|_{2}^{2} - C.
$$
Then
$$
\sup_{t} \| v (t) \|_{H^{1}} < \infty .
$$

Using the Moser-Trudinger inequality for $2v$, we obtain
$$
\sup_{t} \int_{\Omega} e^{2 v} < \infty .
$$
By Jensen's inequality,
$$
\int_{\Omega} e^{v} \geq | \Omega |,
$$
we have
$$
\sup_{t} \|\frac{e^{v}}{\int_{\Omega} e^{v}} \|_{2} < \infty .
$$

Finally we use the two dimensional Neumann semi-group property
$$
L^{2} \longrightarrow L^{\infty}
$$
to estimate
$$
\| e^{t \Delta_ {N}} f \|_ {\infty} \lesssim t^{-1/2} \| f \|_{2}
$$
and then heat kernel integrative property given by 
$$
\int_{0}^{1} r^{-1/2} d r < \infty ,
$$
implies
$$
\sup_{t} \| v (t) \|_{\infty} < \infty .
$$
Then from the bound of average value   $ m(t) $, we obtain the uniform$ L^{\infty} $ bound of the solution $u$.

With the uniform bounds above, we then go back to use the Lyapunov functional in subsection \ref{lyap}, which implies the existence of a convergent subsequence $\{u(t_i)\}$ $(t_i\to\infty)$  of the flow $\{u(t)\}$ and the limit $u_\infty$ is a stationary solution.

This then completes the proof of Theorem\ref{thm:main}. \qed

\vspace{0.2cm}
\noindent{\small{\bf{Acknowledgments:}} { The work here was reported in the seminar of Chongqing University in October 23rd 2026. The author would like to express his gratitude to Prof. Dr. Chunlai Mu at Chongqing University for the invitation and his interest to this work. The author would also like to thank Prof. Liang Cheng for his comments.}

\vspace{0.2cm}


\noindent\textbf{Data Availability Statement}
Data sharing is not applicable to this article because no datasets were generated or analyzed during the current study.


\noindent\textbf{Conflict of interest} The authors declare that they have no conflict of interest.

\noindent\textbf{Code availability}
Not applicable.


\end{document}